\documentclass{article}
\usepackage{latexsym, amsfonts}
\usepackage{amssymb, amsmath}
\usepackage{amsfonts, latexsym}
\usepackage{hyperref}
\usepackage{cite}

\newcommand{\fix}{\mathrm{fix\, }}
\newcommand{\im}{\mathrm{im\, }}
\newcommand{\dom}{\mathrm{dom\,}}
\newcommand{\exd}{\mathrm{exd\,}}
\newcommand{\rank}{\mathrm{rank\, }}

\newtheorem{theorem}{Theorem}
\newtheorem{remark}[theorem]{Remark}
\newtheorem{lemma}[theorem]{Lemma}

\newtheorem{corollary}[theorem]{Corollary}
\newtheorem{proposition}[theorem]{Proposition}

\begin{document}

\title{Isolated and convex subsemigroups of Schr\"{o}der monoid}

\author{Gonca Ay\i k$^{1}$,  Hayrullah Ay\i k$^{1,*}$, Ilinka Dimitrova$^{2}$, J\"{o}rg Koppitz$^{3}$\vspace{3mm}\\
	$^{1}$Department of Mathematics, \c{C}ukurova University, Adana, Turkey \\
	$^{2}$Faculty of Mathematics and Natural Science, \\
	South-West University "Neofit Rilski", Blagoevgrad, Bulgaria \\
	$^{3}$Institute of Mathematics and Informatics,\\
	Bulgarian Academy of Sciences, Sofia, Bulgaria.}

\date{}
\maketitle
\let\thefootnote\relax\footnote{$^{*}$ Corresponding author, e-mail adresses: hayik@cu.edu.tr}

\begin{abstract} The present paper is devoted to the (completely) isolated subsemigroups and the convex subsemigroups of the Schr\"{o}der monoid $\mathcal{PC}_{n}$ on $X_{n}=\{ 1,\ldots ,n\}$. We show that the subsemigroup $\mathcal{PC}_{n,Y}$, $Y\subseteq X_{n}$, consisting entirely of the partial transformations in $\mathcal{PC}_{n}$ with fix set $Y$, is isolated. We calculate the cardinality and the rank of $\mathcal{PC}_{n,Y}$. Furthermore, we present two additional classes of isolated subsemigroups of $\mathcal{PC}_{n}$ and provide a complete classification of the convex subsemigroups of $\mathcal{PC}_{n}$. We then determine their minimal generating sets. 
\end{abstract}  

\vspace{3mm}

\vspace{3mm}

\section{Introduction}

Let $\mathbb{N}$ be the set of the natural numbers, let $n\in \mathbb{N}$, and let $X_{n}=\{1, \ldots, n\}$ be with the standard ordering. For a subset $Y$ of $X_{n}$, a mapping $\alpha : Y\rightarrow X_{n}$ is called a \emph{partial transformation} on $X_{n}$ with domain $Y$, and we write $\dom(\alpha)=Y$. The image of $\alpha$ is denoted by $\im(\alpha)$, i.e. $\im(\alpha) =\{ x\alpha : x\in \dom(\alpha)\}$. If $\dom(\alpha) =X_{n}$, then $\alpha$ is called a \emph{full transformation} on $X_{n}$.  Let $\mathcal{PT}_{n}$ and $\mathcal{T}_{n}$ be the partial and full transformation semigroups on $X_{n}$, respectively. A transformation $\alpha \in \mathcal{PT}_{n}$ is called \emph{order-preserving} if $x<y$ implies $x\alpha\leq y\alpha$ for all $x,y \in \dom(\alpha)$, and \emph{order-decreasing} if $x\alpha\leq x$ for all $x\in \dom(\alpha)$. Let $\mathcal{PO}_{n}$ and $\mathcal{PD}_{n}$ denote the subsemigroups consisting of all order-preserving partial transformations and consisting of all order-decreasing partial transformations in $\mathcal{PT}_{n}$, respectively, and let $\mathcal{PC}_{n}= \mathcal{PO}_{n} \cap \mathcal{PD}_{n}$ be the subsemigroup of $\mathcal{PT}_{n}$ consisting of  all order-preserving and order-decreasing partial transformations. Moreover, let $\mathcal{O}_{n}= \mathcal{PO}_{n} \cap \mathcal{T}_{n}$,\, $\mathcal{D}_{n} =\mathcal{PD}_{n} \cap \mathcal{T}_{n}$, and $\mathcal{C}_{n} =\mathcal{PC}_{n} \cap \mathcal{T}_{n}$. Let $Y$ be a subset of $X_{n}$. For $\alpha\in \mathcal{PT}_{n}$, we denote the restriction of $\alpha$ to $Y$ by $\alpha_{\mid_{Y}}$, and the \emph{fix set} of $\alpha$ by $\fix(\alpha)$, i.e. $\fix(\alpha) =\{x\in \dom(\alpha) : x\alpha =x\}$. In particular, if we denote the identity transformation by $1_{n}$, then its restriction to $Y$ is denoted by $1_{Y}$, the partial identity on $Y$. Let $T$ be any subset of $\mathcal{PC}_{n}$. The set of all idempotents of $T$ is denoted by $E(T)$, i.e. $E(T)=\{ \xi\in T : \xi^{2}=\xi \}$. Notice that $\alpha \in \mathcal{PT}_{n}$ is an idempotent if and only if $\fix(\alpha) = \im(\alpha)$. Moreover, we let 
\begin{eqnarray*}
	&&\mathcal{PO}_{n,Y} =\{ \alpha \in \mathcal{PO}_{n} : \fix(\alpha ) =Y\},\quad
	\mathcal{PC}_{n,Y} =\{ \alpha\in \mathcal{PC}_{n} : \fix(\alpha) =Y\},\\
	&&\,\,\,\,\mathcal{O}_{n,Y} = \mathcal{PO}_{n,Y} \cap \mathcal{T}_{n},\qquad\quad\mbox{and}\qquad\quad\, \mathcal{C}_{n,Y}= \mathcal{PC}_{n,Y} \cap \mathcal{T}_{n}.
\end{eqnarray*}
Notice that $\mathcal{C}_{n,Y} =\emptyset$ if $1\notin Y$. Thus, we suppose $1\in Y$ whenever we consider $\mathcal{C}_{n,Y}$.  

\smallskip

For any non-negative integer $n$, the $n^{\mathtt{th}}$ Catalan number and the (double) Schr\"{o}der number are defined by 
$$C_{n}= \frac{1}{n+1} \binom{2n}{n}\,\, \mbox{ and }\,\, S_{n}= \frac{1}{n} \sum\limits_{r=0}^{n} \binom{n}{r} \binom{n+r}{n-1},$$
respectively. We suppose that $C_{0}=S_{0}=1$ and $C_{-n}=S_{-n}=0$. It is shown in \cite[Theorem 3.1]{PH}, \cite[Proposition 2.3]{LU2}, and \cite[Theorem 2.10]{LU3}, respectively, that $\lvert \mathcal{C}_{n} \rvert =C_{n}$, $\lvert N(\mathcal{C}_{n}) \rvert =C_{n-1}$, and $\lvert \mathcal{PC}_{n} \rvert =S_{n}$. Because of $\lvert \mathcal{C}_{n} \rvert =C_{n}$ and $\lvert \mathcal{PC}_{n} \rvert =S_{n}$, the monoids $\mathcal{C}_{n}$ and $\mathcal{PC}_{n}$ are also known as the Catalan monoid and the Schr\"{o}der monoid, respectively. If $Y=\{ k_{1} <\cdots< k_{r}\}$ is a nonempty subset of $X_{n}$, then it is shown in \cite[Theorems 8 and 10]{AAK} that  
$$\lvert \mathcal{O}_{n,Y} \rvert= C_{k_{1}-1} \left( \prod_{i=2}^{r} C_{k_{i}-k_{i-1}}
\right) C_{n-k_{r}} \mbox{ and } \lvert \mathcal{C}_{n,Y} \rvert= \left( \prod_{i=2}^{r} C_{k_{i}-k_{i-1}-1} \right) C_{n-k_{r}}.$$ 
Furthermore, for each $1\leq r\leq n$, it is concluded that $\lvert \{\alpha \in \mathcal{O}_{n} : \lvert \fix(\alpha) \rvert=r\} \rvert= \frac{r}{n} \binom{2n}{n+r}$ and $\lvert \{\alpha \in \mathcal{C}_{n} : \lvert \fix(\alpha) \rvert=r\} \rvert= \frac{r}{2n-r} \binom{2n-r}{n}$ in \cite{AAK} just as in \cite{PH}. In this paper, we determine the cardinality of $\mathcal{PC}_{n,Y}$ as well as of $E(\mathcal{PC}_{n,Y})$. Necessary and sufficient conditions for both the sets $\mathcal{O}_{n,Y}$ and $\mathcal{PO}_{n,Y}$ to be semigroups are given in \cite[Theorems 2.6 and 2.13]{AAJ}. Moreover, it is shown that $\mathcal{PO}_{n,Y}$ is a left zero semigroup whenever it is a semigroup.

\smallskip

Let $S$ be an arbitrary semigroup with zero element, which is denoted by $0$, i.e. $0s=0=s0$ for every $s\in S$. Then $a\in S$ is called a \emph{nilpotent element} if $a^{r}=0$ for some $r\in \mathbb{N}$, and $S$ is called a \emph{nilpotent semigroup} if $S^{r}=\{0\}$ for some $r\in \mathbb{N}$. We denote the set of all nilpotent elements of $S$ by $N(S)$. It is a well known fact that a finite semigroup $S$ with $0$ is nilpotent if and only if $N(S)=S$, or equivalently, $0$ is the only idempotent in $S$ (see, for example \cite[Proposition 8.1.2]{GM}). The empty transformation on $X_{n}$, denoted by $0_{n}$, is the zero element of $\mathcal{PT}_{n}$, and so also of $\mathcal{PD}_{n}$ and $\mathcal{PC}_{n}$. However,  
$\pi_{n} =\left( \begin{matrix}
	1 & 2 & \cdots & n \\ 
	1 & 1 & \cdots & 1  
\end{matrix}\right)$ 
is the zero element of both $\mathcal{D}_{n}$ and $\mathcal{C}_{n}$, since $1\alpha =1$ for every $\alpha \in \mathcal{D}_{n}$. It is straightforward to verify that a necessary and sufficient condition for an element $\alpha \in \mathcal{C}_{n}$ to be nilpotent is that $\fix(\alpha)= \{1\}$. 

\smallskip

The smallest subsemigroup of a semigroup $S$ containing a nonempty subset $A$ of $S$ is denoted by $\langle A\, \rangle$, and $A$ is called a generating set of $S$ if $S=\langle A\, \rangle$. We define the \emph{rank} of a finite semigroup $S$ by $\rank(S)=\min \{\, \lvert A\rvert :\langle A\, \rangle =S\, \}$. An element $s\in S$ is called \emph{undecomposable} in $S$, if $s\neq tu$ for all $t,u\in S\setminus \{s\}$, and each element in $S\setminus S^{2}$ (if exists) is called \emph{irreducible} element of $S$. Clearly, if $S=\langle A\, \rangle$, then $A$ contains all undecomposable and irreducible elements of $S$. It is straightforward to verify that  $S\setminus S^{2}$ is the unique minimal generating set of $S$ whenever $S$ is a finite nilpotent semigroup. Therefore, the rank of a finite nilpotent semigroup $S$ is $\lvert S\setminus S^{2}\rvert =\lvert S\rvert -\lvert S^{2}\rvert$. That means, if we want to calculate the rank of a finite nilpotent semigroup, then it is enough to know the cardinalities of $S$ and $S^{2}$. The rank of a large number of semigroups of transformations, in particular for semigroups of order-preserving transformation semigroups, is already known. In \cite{GH}, Gomes and Howie determined the ranks of $\mathcal{O}_{n}$ as well as of $\mathcal{PO}_{n}$. In fact, $\rank(\mathcal{O}_{n})=n+1$ and $\rank(\mathcal{PO}_{n})=2n$, respectively. In \cite{GH}, note that $\mathcal{O}_{n}$ as well as $\mathcal{PO}_{n}$ is defined without $1_{n}$, and so the ranks are $n$ and $2n-1$, respectively. The rank of $\mathcal{C}_{n}$ was determined by Higgins to be $n-1$ in \cite{PH}. The rank of $\mathcal{PC}_{n}$ was determined to be $2n-1$ in \cite{ZUA}. For the ranks of various similar transformation semigroups, see \cite{ZF}.
\smallskip

Let $T$ be a proper subsemigroup of a semigroup $S$. Then $T$ is called 
\begin{itemize}
	\item \emph{isolated} if $s\in S$ with $s^{m}\in T$ for some $m\in \mathbb{N}$ implies $s\in T$;
	\item \emph{completely isolated} if $s,t\in S$ with $st\in T$ implies $s\in T$ or $t\in T$; and
	\item \emph{convex} if $s,t\in S$ with $st\in T$ implies $s,t\in T$.
\end{itemize}
It is clear that every completely isolated subsemigroup is isolated, that every convex subsemigroup is completely isolated, and that any convex subsemigroup of a monoid  must contain the identity element. For more information on isolated and convex subsemigroups, we refer the readers to \cite[Section 5.3]{GM}. The isolated and convex subsemigroups of particular transformation semigroups have been studied widely (for examples, see \cite{AAJ,GK,KH,MT,T,Y2,YA}). All isolated and all convex subsemigroups of $\mathcal{T}_{n}$ are determined in \cite{MT}. All isolated and all convex subsemigroups of $\mathcal{I}_{n}$, the injective partial transformation semigroup on $X_{n}$, are determined in \cite{GK,T}. Moreover, isolated and convex subsemigroups of $\mathcal{O}_{n}$,\, $\mathcal{C}_{n}$, and $\mathcal{D}_{n}$, and some algebraic and combinatorial properties of them are studied in \cite{AAJ,KH,YA}, respectively. 

The main goal of the present paper is the description of the (completely) isolated subsemigroups and the convex subsemigroups of the Schr\"{o}der monoid $\mathcal{PC}_{n}$. The algebraic structure of the Schr\"{o}der monoid is investigated in \cite{ZUA}. We present several classes of isolated subsemigroups of $\mathcal{PC}_{n}$. In particular, we prove that the maximal nilpotent subsemigroups of $\mathcal{PC}_{n}$ are isolated. Moreover, we show that $\mathcal{PC}_{n,Y}$ is completely isolated if and only if the size of $Y$ is at least $n-1$. We will also give a complete classification of all convex subsemigroups of $\mathcal{PC}_{n}$. For further related notions, we refer the reader to the sources \cite{GM,H}.

\section{Cardinality of $\mathcal{PC}_{n,Y}$}
\label{Sec:2}

As shown for order-decreasing full transformations in \cite[Lemma 1.1]{LU1}, it is straightforward to verify that $\fix(\delta \lambda)= \fix(\delta) \cap \fix(\lambda)$ for all $\delta, \lambda \in \mathcal{PD}_{n}$. Since $\mathcal{PC}_{n}$ is a subsemigroup of $\mathcal{PD}_{n}$, we first have the following.

\begin{remark}\label{r1}
	For all $\delta, \lambda \in \mathcal{PC}_{n}$, we have $\fix(\delta \lambda)= \fix(\delta) \cap \fix(\lambda)$. Thus, $\fix(\alpha^{r})=\fix(\alpha)$ for all $\alpha\in \mathcal{PC}_{n}$ and all $r\in \mathbb{N}$. \hfill $\square$
\end{remark}
Thus, it follows from Remark \ref{r1} that
$$N(\mathcal{PC}_{n}) =\{ \alpha\in \mathcal{PC}_{n} : \fix(\alpha) =\emptyset \}$$
is a nilpotent subsemigroup of $\mathcal{PC}_{n}$.  

\smallskip

It is shown in \cite[Proposition 3.5]{LU3} that $\lvert E(\mathcal{PC}_{n}) \rvert= \frac{3^{n}+1}{2}$ without any result about the number of idempotents of $\mathcal{PC}_{n,Y}$, where $Y$ is a subset of $X_{n}$. First of all, it is clear that $E(\mathcal{PC}_{n,\emptyset}) =\{0_{n}\}$ and $E(\mathcal{PC}_{n,X_{n}}) =\{1_{n}\}$. For $r,s\in X_{n}$, let
$$[r,s]=\left\{ \begin{array}{cl}
	\{ x\in X_{n} : r\leq x\leq s\} & \mbox{if }\quad r\leq s,\\
	\emptyset & \mbox{if }\quad s<r.
\end{array}\right.$$

\begin{proposition} \label{p2}
	Let $Y$ be a nonempty proper subset of $X_{n}$ with $r$ elements. If $\min(Y)=m$, then $\lvert E(\mathcal{PC}_{n,Y}) \rvert= 2^{n-m-r+1}$.
\end{proposition}

\begin{proof} 
	Let $Y=\{ k_{1}< \cdots< k_{r}\}$, and  so $m=k_{1}$. First of all, observe that $\dom(\xi) \cap [1,m-1] =\emptyset$, i.e. $\dom(\xi) \subseteq [m,n]$, for all $\xi \in E(\mathcal{PC}_{n,Y})$. Notice that if $x\in [m,n] \setminus Y$ exists, then $k_{i}< x< k_{i+1}$ for a unique $1\leq i\leq r$, where $k_{r+1} =n+1$. For any $\xi \in E(\mathcal{PC}_{n,Y})$, since either $x\notin \dom(\xi)$ or $x\xi=k_{i}$ for some $1\leq i\leq r$, there exist two choices for each $x\in [m,n] \setminus Y$. Thus, since $\lvert [m,n] \setminus Y \rvert= n-m-r+1$, we obtain $\lvert E(\mathcal{PC}_{n,Y}) \rvert= 2^{n-m-r+1}$. 
\end{proof}

For example, if we consider the subset $Y=\{2,4\}$ of $X_{5}$, then we have
$$E(\mathcal{PC}_{5,Y})=\left\{ \left(\begin{matrix}
	2&4\\
	2&4
\end{matrix} \right), \left(\begin{matrix}
	2&3&4\\
	2&2&4
\end{matrix} \right), \left(\begin{matrix}
	2&4&5\\
	2&4&4
\end{matrix} \right),
\left(\begin{matrix}
	2&3&4&5\\
	2&2&4&4
\end{matrix} \right)
\right\}. $$

Following Proposition \ref{p2}, we determine another cardinality that offers an alternative proof for the cardinality $\lvert E(\mathcal{PC}_{n}) \rvert= \frac{3^{n}+1}{2}$.

\begin{lemma}\label{l3}
	For each $1\leq m\leq n$, let $E_{n,m}=\{ \xi\in E(\mathcal{PC}_{n}) : \min(\im(\xi)) =m\}$. Then $\lvert E_{n,m}\rvert =3^{n-m}$, and so $\lvert E(\mathcal{PC}_{n}) \rvert =\frac{3^{n}+1}{2}$.
\end{lemma}

\begin{proof} 
	First notice that $1\leq \lvert Y\rvert \leq n-m+1$ if $\min(Y) =m$, and that there exist $\binom{n-m}{r-1}$ subsets of $X_{n}$ such that their cardinalities are $r$ and minimum elements are $m$. Thus, by Proposition \ref{p2}, we have
	$$\lvert E_{n,m}\rvert =\sum_{r=1}^{n-m+1} \binom{n-m}{r-1} 2^{n-m+1-r} =\sum_{r=0}^{n-m} \binom{n-m}{r} 2^{r} =3^{n-m}.$$
	Therefore, since the set $E(\mathcal{PC}_{n}) \setminus \{0_{n}\}$ is the disjoint union of $E_{n,m}$'s, $1\leq m\leq n$, we obtain $\lvert E(\mathcal{PC}_{n}) \rvert =1+ \sum\limits_{m=1}^{n} 3^{n-m}=\frac{3^{n}+1}{2}$, as required. 
\end{proof} 

Now we focus on the cardinality of the subsets we will be interested in. Since $\mathcal{PC}_{n,X_{n}} =\{1_{n}\}$, we will concern with proper subsets of $X_{n}$. First we have the following. 

\begin{proposition}\label{p4}
	The cardinalities of both the sets $\mathcal{PC}_{n,\emptyset}$ and $\mathcal{PC}_{n,\{1\}}$ are the same and equal to the Schr\"{o}der number $S_{n-1}$.
\end{proposition}

\begin{proof} 
	Let $\mathcal{M} \in\{ \mathcal{PC}_{n, \emptyset},\, \mathcal{PC}_{n, \{1\}}\}$, and let $\alpha \in \mathcal{M}$. Then we define the partial mapping $\hat{\alpha} : X_{n-1} \rightarrow X_{n-1}$ with the domain, $\dom(\hat{\alpha}) =\{ x\in X_{n-1} : x+1\in \dom(\alpha) \}$, and by the rule $x\hat{\alpha} =(x+1)\alpha$ for all $x\in \dom(\hat{\alpha})$. Then $\hat{\alpha} \in \mathcal{PC}_{n-1}$, and moreover, it is straightforward to verify that the full mapping $\varphi : \mathcal{M} \rightarrow \mathcal{PC}_{n-1}$, defined by $\alpha \varphi= \hat{\alpha}$ for all $\alpha \in \mathcal{M}$, is a bijection, and so we have $\lvert \mathcal{M} \rvert =S_{n-1}$, as required.  
\end{proof}

If we consider 
$\alpha =\left(\begin{matrix}
	1&2\\
	1&1
\end{matrix}\right)$ and $\beta =\left(\begin{matrix}
	1&3\\
	1&2
\end{matrix}\right)$, then we see that $\varphi : \mathcal{M} \rightarrow \mathcal{PC}_{n-1}$ is not a homomorphism. 

\smallskip

Similar to the ones in \cite[Theorems 8 and 10]{AAK}, we have the following.

\begin{theorem}\label{t5}
	Let $Y=\{ k_{1}< \cdots< k_{r}\}$ be any nonempty proper subset of $X_{n}$. Then the cardinality of $\mathcal{PC}_{n,Y}$ is $\prod\limits_{i=1}^{r+1} S_{m_{i}-1}$, where $m_{1}=\max\{1, k_{1}-1\}$,\ $m_{i}=k_{i}-k_{i-1}$ for $2\leq i\leq r+1$, and $k_{r+1}=n+1$.
\end{theorem}

\begin{proof} 
	Let $\alpha\in \mathcal{PC}_{n,Y}$. For each $1\leq i\leq r+1$, let $\alpha_{i}$ be the restriction of $\alpha$ to the set $[k_{i-1}, k_{i}-1]$ where $k_{0}=1$ and $k_{r+1}=n+1$. Notice that $[k_{0}, k_{1}-1] =\emptyset$ and $\alpha_{0} =0_{1}\in \mathcal{PC}_{1}$ if $k_{1}=1$. Suppose that $k_{1}>1$. For each $2\leq i\leq r+1$, let $m_{i}=k_{i}-k_{i-1}$, and we define the partial map $\hat{\alpha}_{i} : X_{m_{i}} \rightarrow X_{m_{i}}$ with the domain $\dom(\hat{\alpha}_{i}) =\{ x\in X_{m_{i}} : x+k_{i-1}-1\in \dom(\alpha)\}$ by the rule $x\hat{\alpha}_{i} =(x+k_{i-1}-1)\alpha -k_{i-1}+1$ for all $x\in \dom(\hat{\alpha}_{i})$. We suppose $m_{1}=\max\{1, k_{1}-k_{0}\}$ and $\hat{\alpha}_{1} =\alpha_{1}$. Then it is clear that $\hat{\alpha}_{1} \in N(\mathcal{PC}_{m_{1}})$ and that $\hat{\alpha}_{i} \in \mathcal{PC}_{m_{i},\{1\}}$ for every $2\leq i\leq r+1$. Since the mapping 
	$$\psi : \mathcal{PC}_{n,Y} \rightarrow N(\mathcal{PC}_{m_{1}}) \times \mathcal{PC}_{m_{2},\{1\}} \times \cdots \times \mathcal{PC}_{m_{r+1},\{1\}},$$ 
	defined by $\alpha \psi= (\hat{\alpha}_{1},\, \hat{\alpha}_{2}, \ldots, \hat{\alpha}_{r+1})$ for all $\alpha \in \mathcal{PC}_{n,Y}$, is clearly a bijection, by Proposition \ref{p4}, we conclude that $\lvert \mathcal{PC}_{n,Y} \rvert= \prod\limits_{i=1}^{r+1} S_{m_{i}-1}$, as required.  
\end{proof}

\smallskip

Notice that if $Y=\{1\}$, then $m_{1}=1$ and $m_{2}=n$, and so by Theorem \ref{t5}, $\lvert \mathcal{PC}_{n,\{1\}} \rvert =S_{0}S_{n-1} =S_{n-1}$ as in Proposition \ref{p4}.

\section{Isolated subsemigroups}
\label{Sec:3}

Now we turn our attention to the subsets which we should first concern. For each $\varepsilon \in E(\mathcal{PC}_{n})$, let
$$\mathcal{PC}_{n}(\varepsilon) =\{ \alpha \in \mathcal{PC}_{n} : \alpha^{p} =\varepsilon \mbox{ for some } p\in \mathbb{N} \}.$$
Since $\mathcal{PC}_{n}(1_{n}) =\{1_{n}\}$ and $\mathcal{PC}_{n}(0_{n}) =N(\mathcal{PC}_{n})$, we will concern with non-zero singular idempotents of $\mathcal{PC}_{n}$, i.e elements of $E(\mathcal{PC}_{n}) \setminus \{0_{n}, 1_{n}\}$.

\smallskip

Let $\xi\in E(\mathcal{PC}_{n}) \setminus \{0_{n},1_{n}\}$ with $\im(\xi)=\{ k_{1}< \cdots< k_{r}\}$. For every $1\leq i\leq r$, let $k'_{i}$ be the element of  $[k_{i}, k_{i+1}-1]$ such that $[k_{i}, k'_{i}] \subseteq k_{i}\xi^{-1}$ and $k'_{i}+1\notin \dom(\xi)\setminus \{k_{i+1}\}$. Note that $k'_{i}$ exists and it is uniquely determined. Next, we define  
$$k_{i}^{\xi}=\left\{\begin{array}{cl}
	k'_{i} & \mbox{if } k_{i}\xi^{-1} =[k_{i}, k'_{i}],\\
	\min\left( k_{i}\xi^{-1} \setminus [k_{i}, k'_{i}] \right) & \mbox{if } k_{i}\xi^{-1} \neq [k_{i}, k'_{i}]
\end{array}\right.$$
for each $1\leq i\leq r$. Notice that $k_{i}^{\xi}-1\notin \dom(\xi)$ whenever $k_{i}\xi^{-1} \neq [k_{i}, k'_{i}]$. Then we have the following technical result.  

\begin{proposition} \label{p6}
	Let $\xi\in E(\mathcal{PC}_{n})\setminus \{0_{n},1_{n}\}$ with $\im(\xi)=\{ k_{1}< \cdots< k_{r}\}$. 
	\begin{itemize}
		\item [$(i)$] For every $\alpha\in \mathcal{PC}_{n}(\xi)$, we have $\fix(\alpha) =\fix(\xi)$.
		
		\item [$(ii)$] Let $\alpha\in \mathcal{PC}_{n}(\xi)$, i.e. $\alpha^{m} =\xi$ for some $m\in \mathbb{N}$, and let $x\in \dom(\alpha)$. If $x\alpha^{q} \in \fix(\alpha)$ for some $q\in \mathbb{N}$, then $x\in \dom(\xi)$. If $x\alpha^{q} \notin \dom(\alpha)$ for some $q\in \mathbb{N}$, then $x\notin \dom(\xi)$.
		
		\item [$(iii)$] Let $\alpha\in \mathcal{PC}_{n}(\xi)$ and let $1\leq i\leq r$. Then $\dom(\alpha) \cap [k'_{i}+1, k_{i}^{\xi}-1] =\emptyset$. Moreover, $k'_{i}+1 \notin \dom(\alpha)$ whenever $k_{i}\xi^{-1} =[k_{i}, k'_{i}]$ and $k_{i+1} \geq k'_{i}+2$, where $k_{r+1}=n+1$.
		
		\item [$(iv)$] $\mathcal{PC}_{n}(\xi) =\{\xi\}$ if and only if $k_{1}\leq 2$ and for every $1\leq i\leq r$, either $k_{i}\xi^{-1} \subseteq \{k_{i}, k_{i}+1\}$ and $\lvert k_{i+1}-k_{i}^{\xi} \rvert \leq 2$\, or\, $k_{i}\xi^{-1} =\{k_{i}, k_{i}^{\xi}\}$ with $k_{i}^{\xi} >k_{i}+1$ and $\lvert k_{i+1}-k_{i}^{\xi} \rvert \leq 1$,
		where $k_{r+1}=n+1$.
	\end{itemize} 
\end{proposition}

\begin{proof} 
	$(i)$ Let $\alpha\in \mathcal{PC}_{n}(\xi)$ and let $m\in \mathbb{N}$ such that $\alpha^{m} =\xi$. Then, by Remark \ref{r1}, we immediately have $\fix(\alpha) =\fix(\xi)$. 
	
	\smallskip
	
	$(ii)$ Suppose that $x\alpha^{q} \in \fix(\alpha)$ for some $q\in \mathbb{N}$. Then clearly $x\in \dom(\alpha^{p})$ for all $p\in \mathbb{N}$. In particular, $x\in \dom(\alpha^{m}) =\dom(\xi)$.  
	
	\smallskip
	
	Suppose that $x\alpha^{q} \notin \dom(\alpha)$ for some $q\in \mathbb{N}$, and so $x\alpha^{p} \notin \dom(\alpha)$ for all $p\geq q$. However, if we assume $x\in \dom(\xi)=\dom(\alpha^{m})$, i.e. $x\alpha^{m} =x\xi\in \im(\xi)= \fix(\alpha)$, then we have $x\in \dom(\alpha^{p})$ for all $p\geq m$, which is a contradiction. Thus, we conclude that $x\notin \dom(\xi)$.
	
	\smallskip
	
	$(iii)$ If $k_{i}^{\xi}-1 <k'_{i}+1$, then $\dom(\alpha) \cap [k'_{i}+1, k_{i}^{\xi}-1] =\emptyset$ since $[k'_{i}+1, k_{i}^{\xi}-1] =\emptyset$. Suppose that $k'_{i}+1 \leq k_{i}^{\xi}-1$. Assume that there is $x\in \dom(\alpha) \cap [k'_{i}+1, k_{i}^{\xi}-1]$. By $(ii)$, since $k'_{i}\alpha, k_{i}^{\xi} \alpha\in  \dom(\xi)$, i.e. $k'_{i}\alpha, k_{i}^{\xi} \alpha\in [k_{i}, k'_{i}]$, it follows that $k_{i}\leq k'_{i}\alpha \leq x\alpha \leq k_{i}^{\xi}\alpha \leq k'_{i}$. Thus, $x\alpha \in [k_{i}, k'_{i}] \subseteq \dom(\alpha)$, and so we have $x\alpha^{q} =k_{i}$ for some $q\in \mathbb{N}$. By $(ii)$, we obtain $x\in \dom(\xi)$, which contradicts with the choice of $k_{i}^{\xi}$. Therefore, $\dom(\alpha) \cap [k'_{i}+1, k_{i}^{\xi}-1] =\emptyset$.
	
	\smallskip
	
	Suppose that $k_{i}\xi^{-1} =[k_{i}, k'_{i}]$ and $k_{i+1} \geq k'_{i}+2$. Then the choices of $k'_{i}$ and $k_{i}^{\xi}$ imply $k'_{i}+1 \notin \dom(\xi)$. Assume that $k'_{i}+1 \in \dom(\alpha)$. Since $(k'_{i}+1) \alpha \in [k_{i},k'_{i}] \subseteq \dom(\alpha)$, we have $(k'_{i}+1) \alpha^{q} =k_{i}$ for some $q\in \mathbb{N}$. By $(ii)$, we obtain $k'_{i}+1 \in \dom(\xi)$, which is a contradiction. Thus, $k'_{i}+1 \notin \dom(\alpha)$.
	
	\smallskip
	
	$(iv)$ $(\Rightarrow)$ First, notice that $\dom(\xi) \subseteq [k_{1},n]$. Assume that $k_{1}\geq 3$. If we consider the partial mapping $\alpha : \{2\} \cup \dom(\xi) \rightarrow X_{n}$, defined by $2\alpha =1$ and $x\alpha =x\xi$ for all $x\in \dom(\xi)$, then we get $\alpha^{2} =\xi$, and so $\alpha\in \mathcal{PC}_{n}(\xi)$. Moreover, since $2\notin \dom(\xi)$, we have $\alpha \neq\xi$, which is a contradiction. Thus, $k_{1}\leq 2$. 
	
	\smallskip
	
	Let $1\leq i\leq r$. Assume that $\lvert k_{i}\xi^{-1} \rvert \geq 3$. Then there are $x_{1}, x_{2}\in k_{i}\xi^{-1} \setminus \{k_{i}\}$ such that $x<x_{1}<x_{2}$ for all $x\in k_{i}\xi^{-1} \setminus \{x_{1},x_{2}\}$. If we consider the partial mapping $\beta : \dom(\xi) \rightarrow X_{n}$, defined by 
	$$x\beta =\left\{\begin{array}{cl}
		x\xi 	& \mbox{if } x\in \dom(\xi) \setminus \{x_{2}\},\\
		x_{1}	& \mbox{if } x=x_{2},
	\end{array}\right.$$ 
	then we get $\beta^{2} =\xi$, i.e. $\beta\in \mathcal{PC}_{n}(\xi) =\{\xi\}$, which is a contradiction since $x_{2}\beta =x_{1}\neq k_{i}=x_{2}\xi$. Hence $\lvert k_{i}\xi^{-1} \rvert \leq 2$, and so $k_{i}\xi^{-1} \subseteq \{k_{i}, k_{i}+1\}$ or $k_{i}\xi^{-1} =\{k_{i}, k_{i}^{\xi}\}$ with $k_{i}^{\xi} >k_{i}+1$.
	
	\smallskip
	
	Assume that $k_{i}\xi^{-1} \subseteq \{k_{i}, k_{i}+1\}$ and $\lvert k_{i+1}-k_{i}^{\xi} \rvert \geq 3$. Then we have 
	$$k_{i}^{\xi}=k'_{i}= \left\{  \begin{array}{cl}
		k_{i}  &\mbox{if } k_{i}\xi^{-1} =\{k_{i}\},\\
		k_{i}+1 &\mbox{if } k_{i}\xi^{-1} =\{k_{i}, k_{i}+1\},
	\end{array}\right.$$
	and the strictly increasing sequence $k_{i}^{\xi}< k_{i}^{\xi}+1< k_{i}^{\xi}+2< k_{i+1}$. In addition, by the choices of $k'_{i}$ and $k_{i}^{\xi}$, neither $k_{i}^{\xi}+1$ nor $k_{i}^{\xi}+2$ is an element of $\dom(\xi)$. If we consider the partial mapping $\gamma : \dom(\xi) \cup \{k_{i}^{\xi}+2\} \rightarrow X_{n}$, defined by 
	$$x\gamma =\left\{\begin{array}{cl}
		x\xi		& \mbox{if } x\in  \dom(\xi),\\
		k_{i}^{\xi}+1 	& \mbox{if } x=k_{i}^{\xi}+2,
	\end{array}\right.$$
	then we get $\gamma^{2} =\xi$ and $\gamma \neq\xi$, and so $\gamma\in \mathcal{PC}_{n}(\xi) \setminus \{\xi\}$, which is a contradiction. 
	
	\smallskip
	
	Next assume that $k_{i}\xi^{-1} =\{k_{i}, k_{i}^{\xi}\}$ with $k_{i}^{\xi} >k_{i}+1$ and $\lvert k_{i+1}-k_{i}^{\xi} \rvert \geq 2$. Then we have the strictly increasing sequence $k_{i}^{\xi}< k_{i}^{\xi}+1 <k_{i+1}$. Let $K=\dom(\xi) \cap [k_{i}^{\xi}+1 ,k_{i+1}-1]$. If $K\neq \emptyset$, then we consider the partial mapping $\delta : \dom(\xi) \rightarrow X_{n}$, defined by 
	$$x\delta =\left\{\begin{array}{cl}
		k_{i}^{\xi}	& \mbox{if } x\in K,\\
		x\xi		& \mbox{if } x\in  \dom(\xi) \setminus K,
	\end{array}\right.$$
	and so we get $\delta^{2} =\xi$ and $\delta \neq\xi$, i.e. $\delta\in \mathcal{PC}_{n}(\xi) \setminus \{\xi\}$, which is a contradiction. If $K=\emptyset$, then we consider the partial mapping $\theta : \dom(\xi) \cup\{ k_{i}^{\xi}+1\} \rightarrow X_{n}$, defined by 
	$$x\theta =\left\{\begin{array}{cl}
		k_{i}+1	& \mbox{if } x=k_{i}^{\xi}+1,\\
		x\xi		& \mbox{if } x\in  \dom(\xi),
	\end{array}\right.$$
	and so we get $\theta^{2} =\xi$ and $\theta \neq\xi$, i.e. $\theta\in \mathcal{PC}_{n}(\xi) \setminus \{\xi\}$, which is a contradiction. Therefore, for every $1\leq i\leq r$, either $k_{i}\xi^{-1} \subseteq \{k_{i}, k_{i}+1\}$ and $\lvert k_{i+1}-k_{i}^{\xi} \rvert \leq 2$\, or\, $k_{i}\xi^{-1} =\{k_{i}, k_{i}^{\xi}\}$ with $k_{i}^{\xi} >k_{i}+1$ and $\lvert k_{i+1}-k_{i}^{\xi} \rvert \leq 1$,
	where $k_{r+1}=n+1$.
	
	\smallskip
	
	$(\Leftarrow)$ We take an arbitrary element $\alpha$ in $\mathcal{PC}_{n}(\xi)$, and show that $\alpha =\xi$. First notice that $\dom(\xi)\subseteq \dom(\alpha)$ since $\alpha^{m} =\xi$. 
	
	\smallskip
	
	Let $k_{1}=2$, and assume that $1\in \dom(\alpha)$, and so $1\alpha=1$. Then, by Remark \ref{r1}, we have $1\in \fix(\xi)$, which is a contradiction with $\min(\im(\xi))=k_{1}=2$. Thus, $1\notin \dom(\alpha)$. From the order-decreasing property of $\alpha$, we clearly have $1\alpha =1\xi= 1$ whenever $k_{1}=1$. 
	
	\smallskip
	
	Let $1\leq i\leq r$. If $k_{i}\xi^{-1} \subseteq \{k_{i}, k_{i}+1\}$ and $\lvert k_{i+1}-k_{i}^{\xi} \rvert \leq 2$, then either $k'_{i}= k_{i}^{\xi}=k_{i}$ or $k'_{i}= k_{i}^{\xi}=k_{i}+1$. In both cases, there is at most one element between $k_{i}^{\xi}$ and $k_{i+1}$, namely $k_{i+1}-1$. If we assume $k_{i+1}-1\in \dom(\alpha)$, then we have $(k_{i+1}-1)\alpha^{2}=k_{i}$, and so by $(ii)$, $k_{i+1}-1\in \dom(\xi)$ and $(k_{i+1}-1) \xi=k_{i}$ which contradicts with the choice of $k_{i}^{\xi}$. Thus, $k_{i+1}-1\notin \dom(\alpha)$. Since the second case, i.e.  $k_{i}\xi^{-1} =\{k_{i}, k_{i}^{\xi}\}$ and $\lvert k_{i+1}-k_{i}^{\xi} \rvert \leq 1$, is trivial, we conclude that $\alpha =\xi$, as required. 
\end{proof}

For examples regarding Propositions \ref{p6} $(iv)$, let
$\xi_{1}=\left( \begin{matrix}
	2&3&5&8&9\\
	2&2&5&5&9
\end{matrix} \right)$ and  
$\xi_{2}=\left( \begin{matrix}
	2&3&5&8&10\\
	2&2&5&5&10
\end{matrix} \right)$ in $E(\mathcal{PC}_{10})$. Then it is easy to verify that $\mathcal{PC}_{10} (\xi_{1})= \{\xi_{1}\}$ and  
$\left( \begin{matrix}
	2&3&5&8&9&10\\
	2&2&5&5&7&10
\end{matrix} \right)\in \mathcal{PC}_{10} (\xi_{2})$.

\smallskip

Although a complete classifications seems impossible, we will provide several classes isolated subsemigroups of $\mathcal{PC}_{n}$. First, we give the following which is easy to prove.

\begin{lemma}\label{l7}\cite[Lemma 5.3.4]{GM}
	If $T$ is an isolated subsemigroup of a finite semigroup $S$, then for every $f\in E(T)$,
	$$S(f) =\{ s\in S: s^{p} =f\,\mbox{ for some }\, p\in \mathbb{N}\}$$ is a subsemigroup of $T$. Furthermore, $T=\bigcup \limits_{f\in E(T)} S(f)$. \hfill $\square$
\end{lemma}

\smallskip

Let $\xi$ be any idempotent in $\mathcal{PC}_{n} \setminus \{0_{n}, 1_{n}\}$ with $\im(\xi) =\{k_{1} <\cdots< k_{r}\}$. Then we let 
\begin{eqnarray*}
	&& K_{1,\xi}= \bigcup_{i=1}^{r}[k'_{i}+1, k_{i}^{\xi}-1]\quad \mbox{and}\\
	&& K_{2,\xi}= \{k'_{i}+1 : 1\leq i\leq r,\,\,\, k_{i}\xi^{-1} =[k_{i}, k'_{i}], \mbox{ and } k_{i+1} \geq k'_{i}+2\},
\end{eqnarray*}
where $k_{r+1} =n+1$. By Proposition \ref{p6} $(iii)$, we get $\dom(\alpha)\cap \left(K_{1,\xi}\cup K_{2,\xi}\right) =\emptyset$ for every $\alpha\in \mathcal{PC}_{n}(\xi)$. Now we define the \emph{ex-domain} of $\xi$ by
$$\exd(\xi) =X_{n} \setminus \left(\dom(\xi) \cup K_{1,\xi}\cup K_{2,\xi} \cup \{1\} \right).$$ 
Then, by Proposition \ref{p6}, we get 
$$\dom(\xi) \subseteq \dom(\alpha) \subseteq \left( \dom(\xi) \cup \exd(\xi) \right).$$ 
for every $\alpha\in \mathcal{PC}_{n}(\xi)$. As defined above, we observe that $\exd(\xi_{1}) =\emptyset$ and $\exd(\xi_{2}) =\{9\}$. In addition, if
$\xi_{3}=\left( \begin{matrix}
	3&4&6&8&9\\
	3&4&4&4&9
\end{matrix}
\right)\in E(\mathcal{PC}_{11})$, then $\exd(\xi_{3}) =\{2,7,11\}$.

\begin{lemma} \label{l8}
	Let $\xi\in E(\mathcal{PC}_{n})$ and let $\alpha \in \mathcal{PC}_{n}$. Then $\alpha \in \mathcal{PC}_{n}(\xi)$ if and only if 
	\begin{itemize}
		\item [$(i)$]  $\fix(\alpha) =\fix(\xi)$;
		
		\item [$(ii)$] $\dom(\xi) \subseteq \dom(\alpha) \subseteq \left( \dom(\xi) \cup \exd(\xi) \right)$; and
		
		\item [$(iii)$] $(\dom(\xi))\alpha \subseteq \dom(\xi)$ and $(\exd(\xi)) \alpha \cap \dom(\xi) =\emptyset$.
	\end{itemize}
\end{lemma}

\begin{proof} 
	First of all, the claim obviously holds if $\xi=0_{n}$ or $\xi=1_{n}$. Thus, we suppose $\xi\neq 0_{n},1_{n}$ in the rest of the proof.
	
	\smallskip
	
	$(\Rightarrow)$ Let $\im(\xi) =\{k_{1} <\cdots< k_{r}\}$. Since $\alpha \in \mathcal{PC}_{n}(\xi)$,\, we get $\alpha^{m} =\xi$ for some $m\in \mathbb{N}$. We suppose that $\alpha  \neq\xi$ since the case $\alpha =\xi$ is clear. We have already noticed that the first two items hold. Let $x\in \dom(\xi)$, and so $x\in \dom(\alpha)$. Assume that $x\alpha \notin \dom(\xi)$. By Proposition \ref{p6} $(ii)$, we have $x\alpha^{q} \notin \fix(\alpha)$ for all $q\in \mathbb{N}$, which yields the contradiction $x\xi= x\alpha^{m} \notin \fix(\alpha) =\im(\xi)$. Thus, we have $x\alpha \in \dom(\xi)$, i.e. $(\dom(\xi))\alpha \subseteq \dom(\xi)$.
	
	\smallskip
	
	Assume that there is $x\in \exd(\xi)$ such that $x\alpha \in \dom(\xi)$, and so $x\alpha \in \dom(\alpha)$. Since $x\alpha^{m+1} = (x\alpha) \alpha^{m} =(x\alpha)\xi \in \fix(\xi)= \fix(\alpha)$, by Proposition \ref{p6} $(ii)$, we get $x\in \dom(\xi)$, which is a contradiction. Thus, $x\alpha \notin \dom(\xi)$ for all $x\in \exd(\xi)$, i.e. $(\exd(\xi)) \alpha \cap \dom(\xi) =\emptyset$.  
	
	\smallskip
	
	$(\Leftarrow)$ Let $x\in \dom(\alpha) \subseteq (\dom(\xi) \cup \exd(\xi))$. Suppose that $x\in \dom(\xi)$. Then, since $(\dom(\xi))\alpha \subseteq \dom(\xi)$, it follows from the order-preserving property of $\alpha$ that $x\alpha^{q_{x}} \in \fix(\alpha)$ for some $q_{x}\in \mathbb{N}$. If $x\in \exd(\xi)$, then $x\alpha \notin \dom(\xi)$ since $(\exd(\xi)) \alpha \cap \dom(\xi)=\emptyset$. Thus, there exists $q_{x}\in \mathbb{N}$ such that $x\alpha^{q_{x}} \notin \dom(\alpha)$. With this notation and $\dom(\xi) \subseteq \dom(\alpha)$, if we let
	$$m=\max\{ q_{x} : x\in \dom(\alpha)\},$$
	then we get $\alpha^{m} =\xi$, as required. 
\end{proof}

We determine now the maximal nilpotent subsemigroups of $\mathcal{PC}_{n}$. Recall that a nilpotent subsemigroup $T$ of $\mathcal{PC}_{n}$ with $0$ is \emph{maximal} if $T\neq \{0\}$ and it is not contained in any other proper nilpotent subsemigroups of $\mathcal{PC}_{n}$ with $0$. 

\begin{theorem} \label{t9}
	Let $\xi\in E(\mathcal{PC}_{n})$. Then $\mathcal{PC}_{n}(\xi)$ is an isolated subsemigroup of $\mathcal{PC}_{n}$. Moreover, if $\mathcal{PC}_{n}(\xi) \neq \{\xi\}$, then $\mathcal{PC}_{n}(\xi)$ is the unique maximal nilpotent subsemigroup of $\mathcal{PC}_{n}$ with zero element $\xi$. 
\end{theorem}

\begin{proof}
	Let $\alpha$ and $\beta$ be any two elements of $\mathcal{PC}_{n}(\xi)$. By Remark \ref{r1} and Lemma \ref{l8}, it is clear that $\fix(\alpha \beta) =\fix(\xi)$,\, $(\dom(\xi))\alpha \beta \subseteq (\dom(\xi))\beta \subseteq \dom(\xi)$ and $\dom(\alpha \beta) \subseteq \dom(\alpha) \subseteq \left( \dom(\xi) \cup \exd(\xi) \right)$. Moreover, since $(\dom(\xi))\alpha \subseteq \dom(\xi) \subseteq \dom(\beta)$, we have $\dom(\xi) \subseteq \dom(\alpha \beta)$. Let $x\in \dom(\alpha \beta)$ and suppose that $x\in \exd(\xi)$. Since $(\exd(\xi)) \alpha \cap \dom(\xi) =\emptyset$, we get $x\alpha \notin \dom(\xi)$, and so $x\alpha \in \exd(\xi)$. Similarly, $(\exd(\xi)) \beta \cap \dom(\xi) =\emptyset$ implies $x\alpha \beta \notin \dom(\xi)$. Thus, $(\exd(\xi)) \alpha \beta\cap \dom(\xi) =\emptyset$. By Lemma \ref{l8}, we conclude that $\alpha \beta\in \mathcal{PC}_{n}(\xi)$, i.e. $\mathcal{PC}_{n}(\xi)$ is a subsemigroup.
	
	\smallskip
	
	For any $\alpha\in \mathcal{PC}_{n}$, suppose that $\alpha^{r} \in \mathcal{PC}_{n}(\xi)$ for some $r\in \mathbb{N}$. Then $\alpha^ {rm} =(\alpha^ {r})^ {m} =\xi$ for some $m\in \mathbb{N}$, which implies $\alpha \in \mathcal{PC}_{n}(\xi)$, and so $\mathcal{PC}_{n}(\xi)$ is isolated. 
	
	\smallskip
	
	Let $\alpha\in \mathcal{PC}_{n}(\xi)$. Since $\im(\xi)= \fix(\alpha)$, it is clear that $\xi \alpha =\xi$. Moreover, since $\dom(\alpha) \subseteq \left( \dom(\xi) \cup \exd(\xi) \right)$ and $(\exd(\xi)) \alpha \cap \dom(\xi) =\emptyset$, it follows that $\dom(\alpha \xi) \subseteq \dom(\xi)$, and together with $(\dom(\xi))\alpha \subseteq \dom(\xi)$, we obtain $\dom(\alpha \xi) =\dom(\xi)$. Let $x\in \dom(\xi)$. Then there exists $k\in \fix(\xi)$ such that $k\leq x$ and $[k,x]\cap \fix(\xi) =\{k\}$. Now it is clear that $x\alpha \xi=k=x\xi$, and so $\alpha \xi=\xi$. Therefore, $\xi$ is the zero element of $\mathcal{PC}_{n}(\xi)$, and moreover, if $\mathcal{PC}_{n}(\xi) \neq \{\xi\}$, then $\mathcal{PC}_{n}(\xi)$ is the unique maximal nilpotent subsemigroup of $\mathcal{PC}_{n}$ with zero element $\xi$ by the definition of $\mathcal{PC}_{n}(\xi)$. 
\end{proof}

\begin{corollary}\label{c10}
	Let $Y$ be a nonempty proper subset of $X_{n}$. Then $\mathcal{PC}_{n,Y}$ is an isolated subsemigroup of $\mathcal{PC}_{n}$. Moreover, $\xi \alpha =\xi$ for all $\alpha \in \mathcal{PC}_{n,Y}$ and $\xi\in E(\mathcal{PC}_{n,Y})$, i.e. each idempotent of $\mathcal{PC}_{n,Y}$ is a left zero of $\mathcal{PC}_{n,Y}$.
\end{corollary}

\begin{proof} 
	By Remark \ref{r1}, it is clear that $\mathcal{PC}_{n,Y}$ is a subsemigroup of $\mathcal{PC}_{n}$. For $\alpha \in \mathcal{PC}_{n}$, suppose that $\alpha^{m} \in \mathcal{PC}_{n,Y}$ for some $m\in \mathbb{N}$. By Remark \ref{r1}, it is clear that $\alpha\in \mathcal{PC}_{n,Y}$, and so $\mathcal{PC}_{n,Y}$ is isolated. Let $\xi\in E(\mathcal{PC}_{n,Y})$ and let $\alpha\in \mathcal{PC}_{n,Y}$. Since $\im(\xi)= \fix(\alpha)$, we immediately get $\xi \alpha =\xi$. 
\end{proof}

Let $T$ be an isolated subsemigroup of $\mathcal{PC}_{n}$, and let $\xi\in E(T)$. Then it is clear that $\mathcal{PC}_{n}(\xi)$ is a subsemigroup of $T$, and that for all $\xi_{1},\xi_{2}\in E(T)$, there exists $\xi_{3}\in E(T)$ such that $\xi_{1}\xi_{2}\in \mathcal{PC}_{n}(\xi_{3})$. That is why, we need the consider the set of all subsets of $X_{n}$. Let $\mathcal{SL}_{n}$ be the set of all subsets of $X_{n}$. If the binary operation on $\mathcal{SL}_{n}$ is defined by $Y\cdot Z=Y\cap Z$ for all $Y,Z\in \mathcal{SL}_{n}$, then $\mathcal{SL}_{n}$ is a semigroup, and called the \emph{free semilattice} on $X_{n}$. Let $T$ be a subset of $\mathcal{PC}_{n}$ such that $E(T)\neq \emptyset$. For all $\xi_{1}, \xi_{2}\in E(T)$, if there exists $\xi_{3}\in E(T)$ such that $\xi_{1}\xi_{2} \in  \mathcal{PC}_{n}(\xi_{3})$, and if $E(T)$ contains all idempotents of $\mathcal{PC}_{n,\fix(\xi_{3})}$, then $T$ is called an \emph{effective} subset of $\mathcal{PC}_{n}$. Moreover, let
$$sl(T)=\{\, \fix(\xi )\, : \, \xi\in E(T)\, \}.$$
Then, by Remark \ref{r1}, and Lemmas \ref{l7} and \ref{l8}, the following result is obtained immediately.

\begin{corollary}\label{c11} 
	Let $T$ be an effective subset of $\mathcal{PC}_{n}$. Then $T$ is an isolated subsemigroup of $\mathcal{PC}_{n}$ if and only if $T=\bigcup\limits_{\xi\in E(T)} \mathcal{PC}_{n}(\xi)$ and $sl(T)$ is a subsemigroup of $\mathcal{SL}_{n}$. \hfill $\square$
\end{corollary} 

Notice that since every element of $\mathcal{SL}_{n}$ is an idempotent, i.e. $\mathcal{SL}_{n}$ is a band, every subsemigroup of $\mathcal{SL}_{n}$ is isolated. 

\smallskip

Let $\xi_{1}$ and $\xi_{2}$ be two distinct elements of $E(\mathcal{PC}_{n,Y})$, and let $\alpha_{i} \in \mathcal{PC}_{n}(\xi_{i})$ for each $1\leq i\leq 2$. It follows from Remark \ref{r1} that $\alpha_{1} \alpha_{2} \in \mathcal{PC}_{n}(\xi_{3})$ for some $\xi_{3}\in E(\mathcal{PC}_{n,Y})$. We should note that contrary to the fact that $\xi_{1}\xi_{2} =\xi_{1}$, the equality $\xi_{3}=\xi_{1}$ or $\xi_{3}=\xi_{2}$ does not generally hold.

\smallskip

Let $C$ and $D$ be two nonempty subsets of $X_{n}$. If $c<d$ for all $c\in C$ and $d\in D$, then we write $C<D$. If $C=[\min(C), \max(C)]$ is a nonempty subset of $D$, then $C$ is called a \emph{convex} subset of $D$. Moreover, let $P=\{C_{1} ,\ldots, C_{s}\}$ be a partition of $C$. If $C_{i}< C_{i+1}$ for each $1\leq i\leq s-1$, then the partition $P$ is called \emph{ordered}, and written as $P=(C_{1} <\cdots< C_{s})$. If $C_{i}$ is a convex subset of $C$ for each $1\leq i\leq s$, then the partition $P$ is called \emph{convex}. For $\alpha\in \mathcal{PC}_{n} \setminus \{0_{n}\}$, if $\im(\alpha) =\{x_{1}< \cdots< x_{r}\}$, then it is clear that the partition $\dom(\alpha)/ \ker(\alpha) =(x_{1} \alpha^{-1} <\cdots <x_{r} \alpha^{-1})$ of $\dom(\alpha)$ is both convex and ordered.

\begin{proposition}\label{p12}
	Let $\xi\in E(\mathcal{PC}_{n})$ with $\exd(\xi) \neq \emptyset$. Then there exist $\alpha \in \mathcal{PC}_{n}(\xi) \setminus \{\xi\}$ with $\dom(\alpha) =\dom(\xi) \cup \exd(\xi)$.
\end{proposition}

\begin{proof} 
	Suppose that $\fix(\xi) =\{k_{1} <\cdots< k_{r}\}$ since the case $\fix(\xi) =\emptyset$ is trivial. For each $1\leq i\leq r$, let $(K_{i,1} <\cdots< K_{i,s_{i}})$ be the convex and ordered partition of $k_{i}\xi^{-1}$ such that $\min(K_{i,j})-\max(K_{i,j-1})\geq 2$ for each $2\leq j\leq s_{i}$. Thus, $K_{i,1}= [k_{i},k'_{i}]$ and $\min(K_{i,2}) = k_{i}^{\xi}$ whenever $s_{i}\geq 2$. First, we define the mapping $\xi_{c} : \dom(\xi) \rightarrow \dom(\xi)$ by
	$$x\xi_{c} =\left\{ \begin{array}{ll}
		k_{i}   &\mbox{ if } x\in K_{i,1}\mbox{ for } 1\leq i\leq r,\vspace{1mm}\\
		\max(K_{i,j-1}) &\mbox{ if } x\in K_{i,j} \mbox{ for } 1\leq i\leq r \mbox{ and } 2\leq j\leq s_{i}.
	\end{array}\right.$$  
	For each $1\leq i\leq r$, let $K_{s_{i}+1} =\{k_{i+1}\}$ where $k_{r+1}=n+1$. Then notice that for each $x\in \exd(\xi)$, there exists $1\leq i\leq r$ such that either $k'_{i}+2\leq x<k_{i+1}$ if $k_{i}\xi^{-1} =[k_{i},k'_{i}]$ or $\max(K_{i,j})<x<\min(K_{i,j+1})$ for some $2\leq j\leq s_{i}$. Notice also that for any $x\in \exd(\xi)$, if $x-1\in \dom(\xi)$, then $x-1=\max(K_{i,j})$ for some $1\leq i\leq r$ and $2\leq j\leq s_{i}$. Then we define the partial mapping $\alpha^{\xi} : \dom(\xi) \cup \exd(\xi) \rightarrow X_{n}$ by  
	$$x\alpha^{\xi} =\left\{ \begin{array}{ll}
		x\xi_{c}          &\,\mbox{ if } x\in \dom(\xi), \vspace{1mm}\\
		x-1 			  &\,\mbox{ if } x\in \exd(\xi) \mbox{ and } x-1\notin \dom(\xi), \vspace{1mm}\\
		\max(K_{i,j-1})+1 &\begin{array}{l} \mbox{if }x\in \exd(\xi) \mbox{ and }x-1= \max(K_{i,j}) \\
			\mbox{for } 1\leq i\leq r \mbox{ and } 2\leq j\leq s_{i}.
		\end{array}
	\end{array}\right.$$
	Since $\exd(\xi) \neq \emptyset$, we obtain $\alpha^{\xi} \in \mathcal{PC}_{n}(\xi)\setminus \{\xi\}$ with $\dom(\alpha^{\xi}) =\dom(\xi) \cup \exd(\xi)$. 
\end{proof}  

With these notations, we notice that $\alpha^{\xi}$ does not need to be uniquely defined. To give an example for $\alpha^{\xi}$, we consider $\xi=\left(\begin{matrix}
	1&3&4&6&10&11\\
	1&1&1&1&10&10
\end{matrix}\right)\in E(\mathcal{PC}_{13})$. Then observe that $\exd(\xi)=\{5,7,8,9,13\}$, and so from the previous proof, we get 
$\alpha^{\xi}=\left(\begin{array}{ccccccccccc}
	1&3&4&5&6&7&8&9&10&11&13\\
	1&1&1&2&4&5&7&8&10&10&12
\end{array}\right)$ 
in $\mathcal{PC}_{13}(\xi)$. If we let $\zeta=\left(\begin{matrix}
	1&2&3&4&6&7&10&11&12\\
	1&1&1&1&1&1&10&10&10
\end{matrix}\right)\in E(\mathcal{PC}_{13})$, then we get the third idempotent  
$\eta= \alpha^{\xi} \zeta=\left(\begin{matrix}
	1&3&4&5&6&8&10&11&13\\
	1&1&1&1&1&1&10&10&10
\end{matrix}\right)\in E(\mathcal{PC}_{13})$ with image $\{1,10\}$. Moreover, one can give some examples which demonstrate that there are $\xi_{1}, \xi_{2}\in E(\mathcal{PC}_{n})$ and $\alpha_{i} \in \mathcal{PC}_{n}(\xi_{i})$ for each $1\leq i\leq 2$ such that $\xi_{1} \xi_{2}\in \mathcal{PC}_{n}(\xi_{3})$ and $\alpha_{1} \alpha_{2}\in \mathcal{PC}_{n}(\xi_{4})$ for two distinct idempotents $\xi_{3}, \xi_{4}\in E(\mathcal{PC}_{n})$ with the same fix set. All these observations show that a complete classification of isolated subsemigroups of $\mathcal{PC}_{n}$ is so difficult.

\section{Convex subsemigroups}
\label{Sec:4}

For every $2\leq r\leq n-1$, it is shown in \cite[Lemma 2.2]{ZHY} that each element of $\{ \xi\in E(\mathcal{POE}_{n}) : \lvert \fix(\xi) \rvert =r \}$ is undecomposable in $\{ \alpha \in \mathcal{POE}_{n} : \lvert \im(\xi) \rvert \leq r \}$, an ideal of the transformation semigroup $\mathcal{POE}_{n}$ which is isomorphic to $\mathcal{PC}_{n}$. Thus, since $1_{n}$ is the unique element whose image set has cardinality $n$, each element of $\{\xi\in E(\mathcal{PC}_{n}) :\lvert \fix(\xi) \rvert \geq n-1 \}$ is undecomposable in $\mathcal{PC}_{n}$. 

\begin{proposition} \label{p13}
	Let $\xi\in E(\mathcal{PC}_{n})$ and let $Y\subseteq X_{n}$. Then $\mathcal{PC}_{n}(\xi)$ is a completely isolated subsemigroup of $\mathcal{PC}_{n}$ if and only if $\lvert \fix(\xi) \rvert \geq n-1$. Thus, $\mathcal{PC}_{n,Y}$ is a completely isolated subsemigroup of $\mathcal{PC}_{n}$ if and only if $\lvert Y\rvert \geq n-1$.
\end{proposition} 

\begin{proof} 
	Suppose $\lvert \fix(\xi) \rvert \geq n-1$. By Lemma Proposition \ref{p6} $(iv)$, it is clear that $\mathcal{PC}_{n}(\xi) =\{\xi\}$ is a completely isolated subsemigroup of $\mathcal{PC}_{n}$. 
	
	\smallskip
	
	Suppose that $\lvert \fix(\xi) \rvert \leq n-2$. Then there exist four cases: $\lvert k\xi^{-1} \rvert \geq 3$ for some $k\in \fix(\xi)$, or  $\lvert k_{1}\xi^{-1} \rvert =\lvert k_{2}\xi^{-1} \rvert =2$ for two distinct $k_{1}, k_{2}\in \fix(\xi)$, or  $\lvert k_{3}\xi^{-1} \rvert =2$ for a unique $k_{3}\in \fix(\xi)$ and $\lvert k\xi^{-1} \rvert =1$ for all $k\in \fix(\xi) \setminus \{k_{3}\}$, or $\lvert k\xi^{-1} \rvert =1$ for all $k\in \fix(\xi)$.
	
	\smallskip
	
	Suppose that there exists $k\in \fix(\xi)$ such that $\lvert k\xi^{-1} \rvert \geq 3$. If we let $k'=\min(k\xi^{-1} \setminus \{k\})$ and $k''=\max(k\xi^{-1})$, and define the partial mappings $\xi_{1},\, \xi_{2} : \dom(\xi) \rightarrow \dom(\xi)$ by
	\begin{eqnarray*}
		x\xi_{1}=\left\{ \begin{array}{ll} 
			x\xi &\mbox{if } x\in \dom(\xi)\setminus k\xi^{-1},\\
			k' &\mbox{if } x\in k\xi^{-1} \setminus \{k\},\\
			k &\mbox{if } x=k,	
		\end{array} \right. 
		&\hspace{-3mm}{and}&
		x\xi_{2}=\left\{ \begin{array}{ll}
			x\xi &\mbox{if } x\in \dom(\xi)\setminus \{k''\},\\
			k'' &\mbox{if } x=k'',	
		\end{array}	\right. 
	\end{eqnarray*}
	then clearly $\xi_{1}\xi_{2} =\xi$,\, $\fix(\xi_{1}) =\fix(\xi) \cup\{k'\}$, and $\fix(\xi_{2}) =\fix(\xi) \cup\{k''\}$, and so by Lemma \ref{l8}, neither $\xi_{1}$ nor $\xi_{2}$ is in $\mathcal{PC}_{n}(\xi)$.

	\smallskip
	
	Suppose that there exist two distinct $k_{1}, k_{2}\in \fix(\xi)$ such that $k_{1}\xi^{-1} \setminus \{k_{1}\}= \{k'_{1}\}$ and $k_{2}\xi^{-1} \setminus \{k_{2}\}= \{k'_{2}\}$ for some $k'_{1}, k'_{2}\in \dom(\xi)$. If we define the partial mappings $\xi_{3},\, \xi_{4} : \dom(\xi) \rightarrow \dom(\xi)$ by
	\begin{eqnarray*}
		x\xi_{3}=\left\{ \begin{array}{ll} 
			x\xi &\mbox{if } x\in \dom(\xi) \setminus \{k'_{1}\},\\
			k'_{1} &\mbox{if } x=k'_{1},	
		\end{array} \right. 
		&\mbox{and}&
		x\xi_{4}=\left\{ \begin{array}{ll}
			x\xi &\mbox{if } x\in \dom(\xi)\setminus \{k'_{2}\},\\
			k'_{2} &\mbox{if } x=k'_{2},	
		\end{array}	\right. 
	\end{eqnarray*}
	then clearly $\xi_{3} \xi_{4} =\xi$,\, $\fix(\xi_{3}) =\fix(\xi) \cup\{k'_{1}\}$, and $\fix(\xi_{4}) =\fix(\xi) \cup \{k'_{2}\}$, and so by Lemma \ref{l8}, neither $\xi_{3}$ nor $\xi_{4}$ is in $\mathcal{PC}_{n}(\xi)$.   
	
	\smallskip
	
	Suppose that there exists a unique $k_{3}\in \fix(\xi)$ such that $k_{3}\xi^{-1} \setminus \{k_{3}\}= \{k'_{3}\}$ and that $\lvert k\xi^{-1} \rvert =1$ for all $k\in \fix(\xi) \setminus \{k_{3}\}$. Since $\lvert \dom(\xi) \rvert=\lvert \fix(\xi) \rvert +1\leq n-1$, there exists $k_{4}\in X_{n}\setminus \dom(\xi)$. If we define the partial mappings $\xi_{5} : \dom(\xi) \rightarrow \dom(\xi)$ and $\xi_{6} : \dom(\xi) \cup \{k_{4}\} \rightarrow \dom(\xi)$ by
	\begin{eqnarray*}
		x\xi_{5}=\left\{ \begin{array}{ll}
			x\xi &\mbox{if } x\in \dom(\xi)\setminus \{k'_{3}\},\\
			k'_{3} &\mbox{if } x=k'_{3},	
		\end{array}	\right. 
		&\mbox{and}&
		x\xi_{6}=\left\{ \begin{array}{ll} 
			x\xi &\mbox{if } x\in \dom(\xi),\\
			k_{4} &\mbox{if } x=k_{4},	
		\end{array} \right.
	\end{eqnarray*}
	then clearly $\xi_{5} \xi_{6} =\xi$,\, $\fix(\xi_{5}) =\fix(\xi) \cup\{ k'_{3}\}$, and $\fix(\xi_{6}) =\fix(\xi) \cup\{ k_{4}\}$, and so by Lemma \ref{l8}, neither $\xi_{5}$ nor $\xi_{6}$ is in $\mathcal{PC}_{n}(\xi)$.
	
	\smallskip
	
	Suppose that $\lvert k\xi^{-1} \rvert =1$ for all $k\in \fix(\xi)$. Since $\lvert \dom(\xi) \rvert =\lvert \fix(\xi) \rvert \leq n-2$, there exist two distinct $k_{5}, k_{6}\in X_{n}\setminus \dom(\xi)$. For each $7\leq j\leq8$, if we define the partial mapping $\xi_{j} : \dom(\xi) \cup \{k_{j-2}\} \rightarrow \dom(\xi) \cup \{k_{j-2}\}$ by
	$$x\xi_{j}=\left\{ \begin{array}{ll} 
		x\xi &\mbox{if } x\in \dom(\xi),\\
		k_{j-2} &\mbox{if } x=k_{j-2},	
	\end{array} \right.$$ 
	then clearly $\xi_{7} \xi_{8} =\xi$ and $\fix(\xi_{j}) =\fix(\xi) \cup\{k_{j-2}\}$ for each  $7\leq j\leq8$, and so by Lemma \ref{l8}, neither $\xi_{7}$ nor $\xi_{8}$ is in $\mathcal{PC}_{n}(\xi)$. Therefore, $\mathcal{PC}_{n}(\xi)$ is not completely isolated. 
	
	\smallskip
	
	If $\lvert Y\rvert \leq n-2$, then in the previous part, we have shown that for any $\xi\in E(\mathcal{PC}_{n, Y})$, there exist $\alpha, \beta\in \mathcal{PC}_{n}$ with $Y\subsetneqq \fix(\alpha) ,\,\fix(\beta)$ such that $\alpha \beta =\xi$, i.e. $\alpha, \beta\notin \mathcal{PC}_{n,Y}$. Therefore, $\mathcal{PC}_{n,Y}$ is not completely isolated.   
	
	\smallskip
	
	If $\lvert Y\rvert \geq n-1$, then notice that $\mathcal{PC}_{n,Y} =\{1_{Y}\}$ if and only if either $Y=X_{n}$ or $Y=X_{n} \setminus \{1\}$. If $Y=X_{n} \setminus \{k\}$ for $2\leq k\leq n$, then also notice that $\mathcal{PC}_{n,Y} =\{1_{Y}, \xi_{Y}\}$, where $\xi_{Y} : X_{n} \rightarrow Y$ is defined by $x\xi_{Y}=\left\{ \begin{array}{ll}
		x &\mbox{if } x\in Y,\\
		k-1 &\mbox{if } x=k.	
	\end{array}	\right.$ Since every element of $\mathcal{PC}_{n,Y}$ is undecomposable in $\mathcal{PC}_{n}$, we conclude that $\mathcal{PC}_{n,Y}$ is completely isolated, as required. 
\end{proof}

The  following lemma, which is straightforward to verify by the considered definitions (see, also \cite[Exercise 5.3.1]{GM}), gives a classification of the completely isolated subsemigroups of $\mathcal{PC}_{n}$.

\begin{lemma}\label{l14}
	A proper subsemigroup $T$ of an arbitrary semigroup $S$ is completely isolated if and only if $S\setminus T$ is a subsemigroup of $S$. Therefore, if $T$ is completely isolated, then $S\setminus T$ is also completely isolated.	\hfill $\square$
\end{lemma}

Since $(X_{n} \setminus Y_{1})\cap (X_{n} \setminus Y_{2})=X_{n} \setminus (Y_{1}\cup Y_{2})$ for all $Y_{1},\, Y_{2}\subseteq X_{n}$, it follows from Lemma \ref{l14} that a nonempty subset $L$ of $\mathcal{SL}_{n} \setminus\{ \emptyset\}$ is completely isolated if and only if $Y_{1}\cup Y_{2}\in L$ for all $Y_{1},\, Y_{2}\in L$. Moreover, if $L$ is completely isolated, and if $Y\in L$ and $Y\subseteq Z\subseteq X_{n}$, then by the convexity of $L$, we get $Z\in L$ since $Y\cap Z=Y$. In other words, if $L$ is completely isolated, then we get $\{Z :  Y\subseteq Z\subseteq X_{n}\} \subseteq L$ for each $Y\in L$. Thus, for a subset $Y$ of $X_{n}$, we define the set 
\begin{eqnarray*}
	\mathcal{PC}_{n}[Y]&=&\{ \, \alpha\in \mathcal{PC}_{n} : Y\subseteq \fix(\alpha)\, \}.
\end{eqnarray*}
So it is clear that $\mathcal{PC}_{n} [\emptyset] =\mathcal{PC}_{n}$ and $\mathcal{PC}_{n} [X_{n}] =\{1_{n}\}$, and that $\mathcal{PC}_{n}[Y]$ is completely isolated, actually convex subsemigroup of $\mathcal{PC}_{n}$. If $T$ is a completely isolated subsemigroup of $\mathcal{PC}_{n}$, and if $Y=\bigcap\limits_{\xi\in E(T)} \fix(\xi)$, then $T$ is a subsemigroup of $\mathcal{PC}_{n}[Y]$. Certainly, one can easily give completely isolated subsemigroups of $\mathcal{PC}_{n}$ such that $T\neq \mathcal{PC}_{n}[Y]$, where $Y=\bigcap\limits_{\xi\in E(T)} \fix(\xi)$.

\smallskip

If $T$ is a convex subsemigroup of $\mathcal {PC}_{n}$, then clearly  $1_{n}\in T$. Thus, we consider subsemigroups with identity, i.e. submonoids of $\mathcal {PC}_{n}$.

\begin{theorem}\label{t15}
	Let $T$ be a submonoid of $\mathcal{PC}_{n}$ and let $Y=\bigcap\limits_{\xi\in E(T)} \fix(\xi)$. Then $T$ is convex if and only if  $T=\mathcal {PC}_{n}[Y]$.
\end{theorem}

\begin{proof} 
	Let $T$ be a submonoid of $\mathcal{PC}_{n}$ and let $Y=\bigcap\limits_{\xi\in E(T)} \fix(\xi)$. If $sl(T)=\{ Y_{1},\, \ldots,\, Y_{r}\}$, then we fix an idempotent $\xi_{i}$ in $E(T)$ such that $\fix(\xi_{i}) =Y_{i}$ for each $1\leq i\leq r$, and we put $\xi_{Y}=\xi_{1} \cdots \xi_{r}$. Then it is clear that $\xi_{Y}\in E(T)$, and that by Remark \ref{r1}, $\fix(\xi_{Y})=Y$. 
	
	\smallskip
	
	Suppose that $T$ is convex. If $\xi_{1},\, \xi_{2}\in E(T)$ are such that $\im(\xi_{1}) \subseteq \im(\xi_{2})$, then clearly $\xi_{1}\xi_{2} =\xi_{1}$. Thus, if $T$ contains an idempotent with image $U$, then $T$ contains all idempotents with image $U$. In particular, $E(\mathcal{PC}_{n,Y}) \subseteq E(T)$. 
	
	\smallskip
	
	We observe that $E(T) \subseteq E(\mathcal {PC}_{n}[Y])$. Since both $T$ and $\mathcal {PC}_{n}[Y]$ are isolated, by Lemma \ref{l7}, we get 
	$$T=\bigcup\limits_{\xi\in E(T)} \mathcal{PC}_{n}(\xi) \subseteq \bigcup\limits_{\xi\in E(\mathcal {PC}_{n}[Y])} \mathcal{PC}_{n}(\xi) =\mathcal {PC}_{n}[Y].$$ 
	Thus, to complete the proof, we need to show that $\mathcal{PC}_{n}[Y] \subseteq T$. Let $\alpha \in \mathcal{PC}_{n}[Y]$ be arbitrary. Since $\fix((\alpha \xi_{Y})^{p}) =\fix(\alpha \xi_{Y}) =Y$ for all $p\in \mathbb{N}$, there exist $m\in \mathbb{N}$ and $\xi'\in E(\mathcal{PC}_{n,Y}) \subseteq E(T)$ such that $(\alpha \xi_{Y})^{m} =\xi'$, i.e. $\alpha \xi_{Y} \in \mathcal{PC}_{n}(\xi')$, and so $\alpha \xi_{Y}\in T$. By convexity of $T$, we obtain $\alpha \in T$, as required. 
\end{proof}

In order to determine the rank of $\mathcal {PC}_{n}[Y]$ for any nonempty subset $Y$ of $X_{n}$, we recall the following result, for which we have also provided a proof for the reader.

\begin{lemma}\label{l16}
	A proper subsemigroup $T$ of a semigroup $S$ is convex if and only if $S\setminus T$ is an ideal of $S$. Moreover, if $T$ is convex, then every generating set of $S$ contains a generating set of $T$. In particular, if $S=\langle A\, \rangle$ for some $A\subseteq S$, then $T=\langle A\cap T\, \rangle$.
\end{lemma}

\begin{proof} 
	Let $T$ be a convex proper subsemigroup of a semigroup $S$. Then, for all $a\in S\setminus T$ and $s\in S$, since $as\in T$ ($sa\in T$) gives the contraction $a\in T$, we get $as,\, sa\in S\setminus T$. Thus, $S\setminus T$ is an ideal of $S$. Conversely, suppose that $S\setminus T$ is an ideal of $S$. Then, for all $s,t\in S$,\, $st\in T$ implies $s,\, t\in T$ since $s\in S\setminus T$ ($t\in S\setminus T)$ gives the contraction  $st\in S\setminus T$. Thus, $T$ is convex. 
	
	\smallskip
	
	Let $A$ be any generating set of $S$ and let $B=A\cap T$. For any $t\in T$, since $t\in S= \langle A\, \rangle$, there exist $a_{1}, \ldots, a_{r}\in A$ such that $t=a_{1}\cdots a_{r}$. If $r\leq 2$, then clearly $a_{1}, \ldots, a_{r}\in B$. If $r\geq 3$, then the proof is completed in the induction hypothesis since $a_{1}\in B$ and $a_{2}\cdots a_{r}\in T$. 
\end{proof} 

For each $1\leq j\leq n$, let 
$\delta_{j} =\left(\begin{matrix}
	1&\cdots&j-1&j+1&\cdots&n\\
	1&\cdots&j-1&j+1&\cdots&n
\end{matrix}\right)$, and for each $1\leq k\leq n-1$, let 
$\lambda_{k} =\left(\begin{matrix}
	1&\cdots&k-1&k&k+1&k+2&\cdots&n\\
	1&\cdots&k-1&k& k &k+2&\cdots&n
\end{matrix}\right)$. 
It is shown in \cite[Propositions $2$ and $4$]{DK1} that the set
$$A_{n}=\{ \delta_{j} :1\leq j\leq n\} \cup\{ \lambda_{k} :1\leq k\leq n-1\} \cup\{ 1_{n}\},$$ 
consisting of undecomposable idempotents in $\mathcal{PC}_{n}$, is the minimum generating set of $\mathcal {PC}_{n}$, and so $\rank(\mathcal{PC}_{n})=2n$. Thus, by Lemma \ref{l16}, the following result holds immediately.

\begin{corollary}\label{c17}
	Let $Y$ be any subset of $X_{n}$ with $\lvert Y\rvert=r$. Then the set 
	$$\{ \delta_{j} : j\in X_{n} \setminus Y\} \cup\{ \lambda_{k} : k+1\in X_{n} \setminus Y\} \cup\{ 1_{n}\}$$ 
	is the minimum generating set of $\mathcal {PC}_{n}[Y]$, and so 
	$$\hspace{25mm} \rank(\mathcal{PC}_{n}[Y])=\left\{ \begin{array}{ll}
		2n-2r+1 &\mbox{if }\, 1\in Y,\\
		2n-2r &\mbox{if }\, 1\notin Y. 
	\end{array} \right. \hspace{25mm}\square$$  	
\end{corollary}

\section{Ranks of some isolated subsemigroups of $\mathcal {PC}_{n}$}
\label{Sec:5}

For every $n\in \mathbb{N}$, recall that $\lvert N(\mathcal{C}_{n}) =\{ \alpha \in \mathcal{C}_{n} : \fix(\alpha) =\{1\}\} \rvert=C_{n-1}$. In addition, by Proposition \ref{p4}, we obtain that $\lvert N(\mathcal{PC}_{n})\rvert = \lvert \mathcal{PC}_{n,\emptyset}\rvert =S_{n-1}$. It is shown in \cite[Theorem 2]{YK} that $\lvert N(\mathcal{C}_{n})^{2} \rvert=\lvert N(\mathcal{C}_{n-1}) \rvert$. We now state and prove a more general result concerning $N(\mathcal{PC}_{n})$. 

\begin{lemma}\label{l18}
	Let $1\leq r\leq n$. Then $\lvert N(\mathcal{PC}_{n})^{r} \rvert =\lvert N(\mathcal{PC}_{n-r+1}) \rvert$ and $\lvert N(\mathcal{C}_{n})^{r} \rvert =\lvert N(\mathcal{C}_{n-r+1}) \rvert$.
\end{lemma}

\begin{proof} 
	First, we notice that $N(\mathcal{PC}_{n})^{n} =\{0_{n}\}$ but $N(\mathcal{PC}_{n})^{r} \neq \{0_{n}\}$ if $r\neq n$. Let $\alpha \in N(\mathcal{PC}_{n})^{r}$. If $\alpha \neq 0_{n}$, then we observe that $\dom(\alpha) \subseteq [r+1,n]$ and $x\alpha \leq x-r$ for all $x\in \dom(\alpha)$. If we define the partial mapping $\tilde{\alpha} : X_{n-r+1} \rightarrow X_{n-r+1}$ by $x\tilde{\alpha} =(x+r-1)\alpha$ for all $x+r-1 \in \dom(\alpha)$, then it is clear that $\tilde{\alpha} \in N(\mathcal{PC}_{n-r+1})$. Moreover, it is easy to verify that the mapping $\Psi : N(\mathcal{PC}_{n})^{r} \rightarrow N(\mathcal{PC}_{n-r+1})$, defined by $\alpha \Psi= \tilde{\alpha}$ for all $\alpha \in N(\mathcal{PC}_{n})^{r}$, is a bijection. Thus, we get $\lvert N(\mathcal{PC}_{n})^{r} \rvert =\lvert N(\mathcal{PC}_{n-r+1}) \rvert$.  
	
	\smallskip
	
	In the same way, we obtain $\lvert N(\mathcal{C}_{n})^{r} \rvert =\lvert N(\mathcal{C}_{n-r+1}) \rvert$. 
\end{proof} 

Using these facts and a method similar to the one employed in the proofs of \cite[Theorems 3.6 and 3.7]{Y}, we can prove the followings.

\begin{proposition}\label{p19}
	Let $\xi\in E(\mathcal{PC}_{n})$ with $\fix(\xi) =\{k_{1} <\cdots< k_{r}\}$. 
	\begin{itemize}
		\item [$(i)$] If $\exd(\xi) =\emptyset$ and $s\in \{1,2\}$, then $\lvert \mathcal{PC}_{n} (\xi)^{s}\rvert =\prod\limits_{i=1}^{r} C_{m_{i}-s}$, and so $$\rank(\mathcal{PC}_{n} (\xi))=\prod\limits_{i=1}^{r} C_{m_{i}-1} -\prod\limits_{i=1}^{r} C_{m_{i}-2},$$
		where $m_{i}= \lvert k_{i}\xi^{-1} \rvert$ for each $1\leq i\leq r$.
		\item [$(ii)$] If $k_{i} \xi^{-1} =[k_{i}, k'_{i}]$ for each $1\leq i\leq r$ and $s\in \{1,2\}$, then $\lvert \mathcal{PC}_{n} (\xi)^{s} \rvert= S_{k_{1}-s} \prod\limits_{i=1}^{r} C_{p_{i}-s} S_{q_{i}-s}$, and so 
		$$\rank(\mathcal{PC}_{n} (\xi))= S_{k_{1}-1} \prod\limits_{i=1}^{r} C_{p_{i}-1} S_{q_{i}-1}- S_{k_{1}-2}\prod\limits_{i=1}^{r} C_{p_{i}-2} S_{q_{i}-2},$$ 
		where $p_{i}= k'_{i}-k_{i}+1$ and $q_{i}= k_{i+1}-k'_{i}+1$ for each $1\leq i\leq r$, and where $k_{r+1} =n+1$.
	\end{itemize}
\end{proposition}

\begin{proof} 
	$(i)$ Suppose that $\exd(\xi) =\emptyset$ and let $s\in \{1,2\}$. Further, let $K_{i}= k_{i} \xi^{-1} =\{k_{i1} <\cdots< k_{im_{i}}\}$ for each $1\leq i\leq r$. First, observe that $k_{i1}=k_{i}$ and $k_{im_{i}} <k_{i+1}$ for each $1\leq i\leq r$. Moreover, $\{K_{1},\, \ldots,\, K_{r}\}$ is a partition of $\dom(\xi)$, and so of $\dom(\alpha)$ for every $\alpha \in \mathcal{PC}_{n} (\xi)^{s}$. In addition, if $\alpha \in \mathcal{PC}_{n}(\xi)^{s}$, then it follows from Lemma \ref{l8} $(iii)$ and the order-preserving property of $\alpha$ that $K_{i}\alpha \subseteq K_{i}$ for every $1\leq i\leq r$. That is, for each $1\leq i\leq r$ and each $1\leq j\leq m_{i}$, there exists a unique $1\leq j'\leq j$ such that $k_{ij}\alpha =k_{ij'}$, and that $j'\leq j-2$ if $j\geq s+1$ and $j'=1$ if $s=j=2$. 
	
	\smallskip 
	
	Let $\alpha \in \mathcal{PC}_{n}(\xi)^{s}$ be arbitrary. For each $1\leq i\leq r$ and each $j\in X_{m_{i}}$, if we define the full mapping $\alpha_{i} : X_{m_{i}} \rightarrow X_{m_{i}}$ by $j\alpha_{i} =j'$ whenever $k_{ij}\alpha =k_{ij'}$, then it is clear that $\alpha_{i} \in N(\mathcal{C}_{m_{i}})^{s}$. Moreover, if we define the mapping $\psi : \mathcal{PC}_{n}(\xi) \rightarrow N(\mathcal{C}_{m_{1}}) \times \cdots \times N(\mathcal{C}_{m_{r}})$ by $\alpha \psi=( \alpha_{1} ,\,\ldots,\, \alpha_{r})$, for every $\alpha \in \mathcal{PC}_{n}(\xi)$, then it is straightforward to verify that $\psi$ is a bijection. Therefore, it follows from Lemma \ref{l18} that $\lvert \mathcal{PC}_{n} (\xi)^{s}\rvert =\prod\limits_{i=1}^{r}C_{m_{i}-s}$.   
	
	\smallskip
	
	Since $\mathcal{PC}_{n}(\xi)$ is a nilpotent semigroup with zero $\xi$, $\mathcal{PC}_{n}(\xi) \setminus \mathcal{PC}_{n}(\xi)^{2}$ is the unique minimal generating set of $\mathcal{PC}_{n}(\xi)$, and so we obtain the number claimed above as the rank of $\mathcal{PC}_{n}(\xi)$.
	
	\smallskip
	
	$(ii)$ Suppose that $k_{i} \xi^{-1} =[k_{i}, k'_{i}]$ for each $1\leq i\leq r$ and let $s\in \{1,2\}$. Further, let $K_{i}=k_{i} \xi^{-1} =\{k_{i1} <\cdots< k_{ip_{i}}\}$, and let $K'_{i}=[k'_{i}+1, k_{i+1}-1]$ for each $0\leq i\leq r$ where $k'_{0}=0$. First, we observe that $k_{i1}=k_{i}$  and $k'_{i}= k_{ip_{i}}=k_{i}+p_{i}-1 <k_{i+1}$ for each $1\leq i\leq r$. Moreover, let $K'_{i}=\{k'_{i1} <\cdots< k'_{iq_{i}}\}$ whenever $K'_{i}\neq \emptyset$ for $0\leq i\leq r$. In particular, $k'_{01}=1$ and $k_{1}-1=q_{0}$ whenever $K'_{0}\neq \emptyset$. Then we also observe that $k'_{i1}= k'_{i}+1$ and $k_{i+1}-1= k'_{iq_{i}} =k'_{i} +q_{i}$ for $1\leq i\leq r$. 
	
	\smallskip
	
	Let $\alpha \in \mathcal{PC}_{n}(\xi)^{s}$. From Lemma \ref{l8} $(iii)$, Proposition \ref{p6} $(iii)$, and the order-preserving and order-decreasing properties of $\alpha$, it follows that $K_{i} \alpha \subseteq K_{i}$,\, $k'_{i1}\notin \dom(\alpha)$ and $k'_{i1}\leq k'_{ij}\alpha <k'_{ij}$ for every $1\leq i\leq r$ and $2\leq j\leq q_{i}$ whenever $K'_{i} \neq \emptyset$. That is, for each $1\leq i\leq r$ and each $1\leq j\leq p_{i}$, there exists a unique $1\leq j'\leq j$ such that $k_{ij}\alpha =k_{ij'}$ and that $j'\leq j-2$ if $j\geq p+1$ and $j'=1$ if $p=j=2$. For each $1\leq i\leq r$, if we define the full mapping $\alpha_{i} : X_{p_{i}} \rightarrow X_{p_{i}}$ by $j\alpha_{i} =j'$ whenever $k_{ij}\alpha =k_{ij'}$ for each $j\in X_{p_{i}}$, then it is clear that $\alpha_{i} \in N(\mathcal{C}_{p_{i}})^{s}$. Let $0\leq i\leq r$. For each $2\leq j\leq q_{i}$ with $k'_{ij}\in \dom(\alpha)$, there exists a unique $1\leq j''< j$ such that $k'_{ij}\alpha =k'_{ij''}$ whenever $\lvert K'_{i} \rvert>1$. If $K'_{i}= \emptyset$ or $K'_{i}=\{k'_{i}+1\}$, i.e. $\lvert K'_{i} \rvert \leq1$, then we define $\alpha'_{i} =0_{q_{i}}\in N(\mathcal{PC}_{q_{i}})^{s}$. Otherwise, if we define the partial mapping $\alpha'_{i} : X_{q_{i}} \rightarrow X_{q_{i}}$ by $j\alpha'_{i} =j''$ whenever $k'_{ij}\alpha =k'_{ij''}$ for each $j\in X_{q_{i}}$ with $k'_{ij}\in \dom(\alpha)$, then it is also clear that $\alpha'_{i} \in N(\mathcal{PC}_{q_{i}})^{s}$. 
	
	\smallskip
	
	Finally, if we define the mapping 
	$$\phi : \mathcal{PC}_{n}(\xi)^{s} \rightarrow N(\mathcal{PC}_{q_{0}})^{s} \times N(\mathcal{C}_{p_{1}})^{s} \times N(\mathcal{PC}_{q_{1}})^{s} \times \cdots \times N(\mathcal{C}_{p_{r}})^{s} \times N(\mathcal{PC}_{q_{r}})^{s}$$ 
	by $\alpha \phi=( \alpha'_{0},\, \alpha_{1},\, \alpha'_{1},\, \ldots,\, \alpha_{r},\, \alpha'_{r})$ for every $\alpha \in \mathcal{PC}_{n}(\xi)$, then it is also straightforward to verify that $\phi$ is a bijection. Therefore, it follows from Lemma \ref{l18} that $\lvert \mathcal{PC}_{n} (\xi)^{s}\rvert =S_{k_{1}-s}\prod\limits_{i=1}^{r}C_{p_{i}-s}S_{q_{i}-s}$. Similarly, we obtain the number claimed above as the rank of $\mathcal{PC}_{n}(\xi)$. 
\end{proof}

Let $G_{n}=\{ \alpha\in N(\mathcal{C}_{n}) : x\alpha =x-1 \mbox{ for some } x\in [3,n] \}$. Then it is shown in \cite[Lemma 1]{YK} that $G_{n}= N(\mathcal{C}_{n}) \setminus N(\mathcal{C}_{n})^{2}$, which is the minimum generating set of $N(\mathcal{C}_{n})$. Now let  
$$H_{n}=\{ \alpha\in N(\mathcal{PC}_{n}) : x\alpha =x-1 \mbox{ for some } x\in [2,n]\cap \dom(\alpha) \}$$
Then one can show that $H_{n}= N(\mathcal{PC}_{n}) \setminus N(\mathcal{PC}_{n})^{2}$. After all these observations, we present our last main theorem.

\begin{theorem}\label{t21}
	Let $Y=\{k_{1} <\cdots<k_{r}\}$ be a nonempty subset of $X_{n}$ and let $m=k_{1}$. If $2\leq m$,\, $k_{i+1}-k_{i}\leq 2$ for all $1\leq i\leq r-1$ and $n-1\leq k_{r}$, then for every $\xi\in E(\mathcal{PC}_{n,Y})$,\, $\mathcal{PC}_{n}(\xi)$ and $N(\mathcal{PC}_{m-1})$ are isomorphic. In particular, 
	$$\rank(\mathcal{PC}_{n,Y})=2^{n-m-r+1}\left(S_{m-2}-S_{m-3}\right).$$
\end{theorem}

\begin{proof} 
	Suppose that $2\leq m$,\, $k_{i+1}-k_{i}\leq 2$ for all $1\leq i\leq r-1$ and $n-1\leq k_{r}$. Let $\xi\in \mathcal{PC}_{n,Y}$ and $\alpha \in \mathcal{PC}_{n}(\xi)$. First, we note that $\dom(\xi) \subseteq [m,n]$ and $\exd(\xi) \subseteq [2,m-1]$. Then we define the partial mapping $\widehat{\alpha} : X_{m-1} \rightarrow X_{m-1}$ by $x\widehat{\alpha} =x\alpha$ for all $x\in \dom(\alpha) \cap X_{m-1}$, i.e. $\widehat{\alpha} =\alpha_{\mid_{X_{m-1}}}$. Since $\fix(\widehat{\alpha}) =\fix(\alpha) \cap X_{m-1} =\emptyset$, we get $\widehat{\alpha}\in N(\mathcal{PC}_{m-1})$, and moreover, $\widehat{\alpha\beta} =\widehat{\alpha} \widehat{\beta}$ for all $\beta\in \mathcal{PC}_{n}(\xi)$. Thus, it is clear that the mapping $\varphi : \mathcal{PC}_{n}(\xi) \rightarrow N(\mathcal{PC}_{m-1})$, defined by $\alpha \varphi= \widehat{\alpha}$ for all $\alpha\in \mathcal{PC}_{n}(\xi)$, is an isomorphism. Since $N(\mathcal{PC}_{m-1})$ is a nilpotent semigroup, $H_{m-1}= N(\mathcal{PC}_{m-1}) \setminus N(\mathcal{PC}_{m-1})^{2}$ is the minimum generating set of $N(\mathcal{PC}_{m-1})$. Thus, by Lemma \ref{l18}, we get $\rank(\mathcal{PC}_{n}(\xi)) =\rank(N(\mathcal{PC}_{m-1})) =S_{m-2}-S_{m-3}$.   
	
	\smallskip
	
	If $m\leq 2$, then it is clear that $\mathcal{PC}_{n,Y} =E(\mathcal{PC}_{n,Y})$, and so by Corollary \ref{c10}, $\mathcal{PC}_{n,Y}$ is a left zero semigroup whose minimum generating set is itself. Suppose that $m\geq 3$, and let
	$$H_{n,m}=\{ \alpha\in \mathcal{PC}_{n,Y} : x\alpha =x-1 \mbox{ for some } x\in [2, m-1] \cap \dom(\alpha) \}.$$
	Since $\fix(\alpha) \cap [2,m-1]= \emptyset$ for all $\alpha \in \mathcal{PC}_{n,Y}$, it is straightforward to show that each element of $H_{n,m}$ is undecomposable in $\mathcal{PC}_{n,Y}$, and so every generating set of $\mathcal{PC}_{n,Y}$ has to contain $H_{n,m}$. Thus, we get $\rank(\mathcal{PC}_{n,Y}) \geq \lvert H_{n,m}\rvert$. Moreover, for each $\xi\in E(\mathcal{PC}_{n,Y})$, let $H_{m}^{\xi}=H_{n,m} \cap \mathcal{PC}_{n}(\xi)$. Since $H_{m}^{\xi} \varphi=H_{m-1}$ is the minimum generating set of $N(\mathcal{PC}_{m-1})$, $H_{m}^{\xi}$ is the minimum generating set of $\mathcal{PC}_{n}(\xi)$ due to the isomorphism. It is easy to verify that $\mathcal{PC}_{n,Y}= \bigcup\limits_{\xi\in E(\mathcal{PC}_{n,Y})} \mathcal{PC}_{n}(\xi)$. Thus,
	\begin{eqnarray*}
		\mathcal{PC}_{n,Y} &=&\bigcup\limits_{\xi\in E(\mathcal{PC}_{n,Y})} \mathcal{PC}_{n}(\xi) =\bigcup\limits_{\xi\in E(\mathcal{PC}_{n,Y})}\langle H_{m}^{\xi}\rangle \subseteq \langle H_{n,m}\rangle \subseteq  \mathcal{PC}_{n,Y},
	\end{eqnarray*}
	and so $\mathcal{PC}_{n,Y} =\langle H_{n,m}\rangle$. Since $H_{n,m}$ is a disjoint union of the $H_{m}^{\xi}$'s, $\xi\in E(\mathcal{PC}_{n,Y})$, by Proposition \ref{p2}, we conclude that $\rank(\mathcal{PC}_{n,Y}) =2^{n-m-r+1} (S_{m-2}-S_{m-3})$. 
\end{proof} 

\section*{Author contributions}
\noindent All authors contributed equally to the preparation of the original draft and to the review and editing of the manuscript.

\section*{Disclosure statement}
\noindent The authors report there are no competing interests to declare.

\section*{Declaration of generative AI use}
\noindent The authors report generative AI was not used in their research or preparation of this manuscript.

\end{document}